\documentclass[11pt]{amsart}

\usepackage[letterpaper,margin=1in,headheight=14pt,footskip=16pt]{geometry}
\usepackage{extpfeil}
\usepackage{fancyhdr}
\usepackage{cite}
\usepackage{tikz-cd}
\usetikzlibrary{positioning, arrows.meta}
\usepackage{amsmath,amssymb,amsthm}
\usepackage{mathtools}
\mathtoolsset{showonlyrefs}
\usepackage{mathrsfs}
\allowdisplaybreaks
\numberwithin{equation}{section}

\usepackage{array,booktabs}
\usepackage{enumitem}
\setlist{itemsep=3pt,topsep=5pt}
\usepackage{xcolor}

\newcommand{\QQ}{\mathbb{Q}}
\newcommand{\CC}{\mathbb{C}}
\newcommand{\ZZ}{\mathbb{Z}}
\newcommand{\TT}{\mathbb{T}}
\newcommand{\Kum}{\mathrm{Kum}}

\newcommand{\cO}{ \mathcal{O}}
\newcommand{\cH}{ \mathcal{H}}
\newcommand{\cW}{ \mathcal{W}}
\newcommand{\cD}{ \mathcal{D}}
\newcommand{\cU}{ \mathcal{U}}
\newcommand{\cV}{ \mathcal{V}}

\DeclareMathOperator{\CH}{CH}

\DeclareMathOperator{\cl}{cl}
\DeclareMathOperator{\codim}{codim}

\DeclareMathOperator{\id}{id}

\DeclareMathOperator{\ord}{ord}

\DeclareMathOperator{\Aut}{Aut}
\DeclareMathOperator{\Hilb}{Hilb}
\DeclareMathOperator{\Hom}{Hom}
\DeclareMathOperator{\Supp}{Supp}
\DeclareMathOperator{\arm}{arm}
\DeclareMathOperator{\leg}{leg}
\DeclareMathOperator{\ddiv}{div}
\DeclareMathOperator{\Sym}{Sym}

\newtheorem{theorem}{Theorem}[section]
\newtheorem{proposition}[theorem]{Proposition}
\newtheorem{lemma}[theorem]{Lemma}
\newtheorem{corollary}[theorem]{Corollary}

\theoremstyle{definition}
\newtheorem{definition}[theorem]{Definition}
\theoremstyle{remark}
\newtheorem{remark}[theorem]{Remark}
\theoremstyle{conjecture}
\newtheorem{conjecture}[theorem]{Conjecture}
\newtheorem{example}[theorem]{Example}

\usepackage[colorlinks=true,linkcolor=blue!40!black,citecolor=blue!40!black,
            urlcolor=blue!40!black]{hyperref}
\hypersetup{
  pdftitle={On the Hodge conjecture for hyper-K\"ahler varieties of generalized Kummer type: the remaining cases},
  pdfauthor={Xueqing Wen, Yaoxiong Wen},
}

\usepackage{todonotes}
\definecolor{pistachio}{rgb}{0.58, 0.77, 0.45}
\definecolor{eggshell}{rgb}{0.94, 0.92, 0.84}

\title{On the Hodge conjecture for hyper-K\"ahler varieties of generalized Kummer type: the remaining cases}
\author{Xueqing Wen}
\address{Chongqing University of Technology, No.~69 Hongguang Avenue, Banan District, Chongqing 400054, China}
\email{wenxq@cqut.edu.cn}

\author{Yaoxiong Wen}
\address{School of Mathematical Sciences, Zhejiang University, 866 Yuhangtang Road, Hangzhou 310058, China}
\email{y.x.wen.math@gmail.com}

\subjclass[2020]{14C30, 14C15, 14J42, 14C05}

\keywords{generalized Kummer varieties, Hodge conjecture, standard conjectures, algebraic cycles, Hilbert schemes, equivariant localization}

\begin{document}

\begin{abstract}
    Recently, Floccari and Fu~\cite{FF} proved the Hodge conjecture for hyper-K\"ahler varieties of generalized Kummer type whose dimension is divisible by four. For the remaining dimensions $2n$ with $n\geq 3$ being odd, building on Floccari's geometric constructions~\cite{FloccariSixfold, FloccariK3}, we compute intersection numbers via equivariant localization and then realize the regular representation of $(\ZZ/(n+1)\ZZ)^4$ by algebraic classes in the middle cohomology of every projective variety of $\Kum^n$-type. Combining this construction with the Lefschetz standard conjecture, which follows from the results of Foster~\cite{FosterLSC} and Donovan--Wang--Zhang~\cite{DWZ}, and following the strategy of Floccari and Fu~\cite{FF}, we prove that the Hodge conjecture holds for these varieties and all of their powers.
\end{abstract}

\maketitle

\medskip
{\small\tableofcontents}

\section{Introduction}\label{sec:introduction}

Let $A$ be an abelian surface and 
\[
	\Sigma_A: A^{[n+1]} \longrightarrow A^{(n+1)} \longrightarrow A
\]
be the summation map, where $A^{[n+1]}$ is the Hilbert scheme of points on $A$. The \emph{generalized Kummer variety} is defined as
\[
    K^n(A)=\Sigma_A^{-1}(0).
\]
For $n\geq 1$, this is a hyper-K\"ahler
variety of dimension $2n$ \cite{Beauville}. For $n \geq 2$, an irreducible holomorphic symplectic manifold $K$ is said to be of \emph{$\Kum^n$-type} if it is deformation equivalent to $K^n(A)$. The group $\Aut_0(K)$ of automorphisms acting trivially on $H^2(K,\ZZ)$ contains the distinguished normal subgroup
\[
 \Gamma_{N}\simeq(\ZZ/N\ZZ)^4,\qquad N=n+1
\]
which acts trivially on $H^2$ and $H^3$. On the standard model it is the
group of $N$-torsion points $A[N]$ acting by translations.

The Kuga--Satake construction relates the second cohomology of a projective hyper-K\"ahler variety $X$ to the cohomology of an abelian variety $\mathrm{KS}(X)$. More generally, the Hodge structure on the full cohomology of $X$ belongs to the tensor category generated by $H^1(\mathrm{KS}(X),\QQ)$. The Hodge conjecture predicts that this relation can be realized by algebraic correspondences. Motivated by this expectation, Floccari and Fu formulated the following conjecture.

\begin{conjecture}[{\cite[Conjecture~1.1]{FF}}]
\label{conj:motivationKS}
Let $X$ be a projective hyper-K\"ahler variety. Then $X$ is motivated by its Kuga--Satake variety $\mathrm{KS}(X)$.
\end{conjecture}

For smooth projective varieties $X$ and $Y$, we say that $X$ is \emph{motivated} by $Y$ if its homological motive $\mathsf h(X)$ lies in the thick tensor subcategory of homological motives generated by $\mathsf h(Y)$.

If $K$ is a hyper-K\"ahler variety of $\Kum^n$-type, O'Grady \cite{OGrady} and Markman \cite{Markman} showed that $\mathrm{KS}(K)$ is isogenous to a power of the third intermediate Jacobian $J$ of $K$, which is an abelian fourfold of Weil type with trivial discriminant. The Hodge conjecture holds for $J$ and all its powers~\cite{Markman, GR26, FloccariK3, FloccariFuWeil}. 

Conjecture~\ref{conj:motivationKS} was established for varieties of $\Kum^2$-type by Floccari and Varesco \cite{FloccariVaresco} and for varieties of $\Kum^3$-type by Floccari \cite{FloccariSixfold}. Recently, using Foster's theorem on the Lefschetz standard conjecture for varieties of generalized Kummer type of dimension divisible by four \cite{FosterLSC}, Floccari and Fu proved Conjecture~\ref{conj:motivationKS} for all varieties of $\Kum^n$-type with $n$ even \cite[Theorem~1.2]{FF}. Consequently, they obtained the following result.

\begin{corollary}[{\cite[Corollary~1.3]{FF}}]
    Let $K$ be a projective variety of $\Kum^n$-type for some even integer $n \geq 2$. Then the Hodge conjecture holds for $K$ and all of its powers.
\end{corollary}

The purpose of this paper is to deal with the case when $n$ is odd. We use the strategy developed by Floccari \cite{FloccariSixfold}, Floccari and Fu \cite{FF}, which reduces the problem to the construction of algebraic classes in the nontrivial isotypic components of the cohomology. 

When $n$ is even, Floccari and Fu \cite{FF} showed that the fundamental classes of the maximal-dimensional fixed components of certain involutions span a regular representation of $\Gamma_N$ in the middle cohomology. When $n$ is odd, however, the corresponding fixed components have dimension $n+1$ rather than $n$, and the translation action on these components factors through $\Gamma_N/\Gamma_N[2]$ where $\Gamma_N[2]:=\ker [2]$ for $[2]: \Gamma_N \rightarrow \Gamma_N$. Thus, even after multiplying their fundamental classes by an ample divisor class, the resulting middle-degree classes cannot account for the characters that are nontrivial on $\Gamma_N[2]$.

To recover the missing characters, we use the divisors on these fixed components described by Floccari \cite{FloccariK3}. By computing intersection numbers against suitable fibres of the Hilbert--Chow morphism, we show that the Gysin images of these divisors after modifications, together with the above middle-degree classes, span a regular representation of $\Gamma_N$. The main ingredient in these computations is to reduce the global intersection numbers to local ones on Hilbert schemes of points on the plane via equivariant localization, which follows an idea of Nakajima \cite{NakajimaHeisenberg}. We further show that the Gysin images of those divisors remain algebraic under projective deformations. This yields a regular representation of $\Gamma_N$ consisting of algebraic classes in the middle cohomology of every projective variety of $\Kum^n$-type with $n$ odd.

Combining our result with Floccari and Fu's result, we obtain the following theorem.

\begin{theorem}\label{intro:hodge}
Let $K$ be a projective variety of $\Kum^n$-type, with $n\geq2$, and let
$J$ be the third intermediate Jacobian of $K$. Then $K$ is motivated by $J$, and the Hodge conjecture holds for $K$ and all of its powers.
\end{theorem}

\subsection{Idea of the proof}

The $\Gamma_N$-action decomposes $H^*(K,\CC)$ into isotypic parts, i.e.,
\[
    H^*(K,\CC)= \oplus_{\chi} H^*(K,\CC)_\chi,\quad \chi: \Gamma_N \longrightarrow \CC^*.
\]
For $d\mid N$, let $S_d^*(K)$ be the corresponding rational cohomological summand of $H^*(K,\QQ)$, so that
\[
 S_d^*(K)\otimes\CC
   =\bigoplus_{\ord(\chi)=d}H^*(K,\CC)_\chi,
 \qquad S_1^*(K)=H^*(K,\QQ)_1=H^*(K,\QQ)^{\Gamma_N}.
\]
Using the Chen--Ruan cohomology description of the cohomology of generalized Kummer variety $K^n(A)$ \cite{FTV}, together with deformation equivalence, we can find that
\[
    S^j_d(K)=0, \quad \text{whenever} \quad j<2(N-N/d) \quad \text{or} \quad j>2(N+N/d-2).
\]
Set 
\[
S^{\mathrm{low}}_d:=S^{2(N-N/d)}_d(K)\quad \text{and} \quad S_d^{\mathrm{top}}:=S^{2(N+N/d-2)}_d(K).
\]

Moreover, we recall the following key results of Floccari
and Fu concerning the cyclic-module structure of
the isotypic components.

\begin{proposition}[{\cite[Corollary~6.4 and Theorem~2.6]{FF}}]\label{prop:intro_cyclic_module}
    For any character $\chi\in\widehat{\Gamma}_N$ of order $d$,
    there exists a nonzero class
    $\eta_\chi\in H^{2(N-N/d)}(K,\CC)_\chi$
    such that
    \[
        H^k(K,\CC)_\chi=
        \begin{cases}
            0, & \text{if} \quad k<2(N-N/d),\\
            \CC\eta_\chi, & \text{if} \quad k=2(N-N/d).
        \end{cases}
    \]
    Moreover, cup product induces a surjective map
    \[
        S_1^*\otimes S_d^{\mathrm{low}}
        \longrightarrow S_d^*.
    \]
\end{proposition}

The rational Hodge conjecture for the invariant part $S_1^*$ follows from the result of Floccari and Fu \cite[Theorem~2.1]{FF}, which shows that the corresponding invariant motive is motivated by the third intermediate Jacobian $J$ of $K$, together with the known Hodge conjecture for all powers of $J$ \cite[Theorem~1.3]{FloccariK3}. 

By the above Proposition~\ref{prop:intro_cyclic_module}, it therefore suffices to establish the algebraicity of $S_d^{\mathrm{low}}$ for every divisor $d$ of $N$. Rather than constructing algebraic representatives of these lowest-degree classes directly, we first construct a regular representation of $\Gamma_N$ consisting of algebraic classes in the middle cohomology. Combining the cyclic-module structure with Poincar\'e duality and the semisimplicity of polarizable rational Hodge structures, we then obtain the algebraicity of $S_d^{\mathrm{top}}$. Finally, using the Lefschetz standard conjecture, we apply the algebraic inverse of the relevant hard Lefschetz isomorphism to deduce the algebraicity of $S_d^{\mathrm{low}}$.

\subsubsection{Construction of algebraic cycles}

Let $K_0=K^n(A)$ and $N=n+1$. For  $t \in \Gamma_N$, consider the involution
\[
    f_t:A\longrightarrow A,\qquad x\longmapsto t-x,
\]
which induces an involution on $K_0$, denoted by the same notation. For $b \in \Gamma_N$, let $T_b$ denote translation by $b$. The identity
\[
    T_b \circ f_t \circ T_{-b} = f_{t+2b}
\]
implies that $f_t$ is conjugate to $f_0$ for every $t \in 2\Gamma_N$. By \cite[Theorem~3.9]{KMO} (see also the erratum \cite{KMOerr}), the fixed locus $K_0^{f_t}$ has a unique irreducible component $Z_t$ of maximal dimension
\begin{itemize}
    \item $n$ for all $t \in \Gamma_N$ when $N$ is odd,
    \item $n+1$ for $t \in 2\Gamma_N$ when $N$ is even.
\end{itemize}
Moreover, $T_b(Z_t) = Z_{t+2b}$. 

When $n$ is even, $\Gamma_N$ acts transitively on $\{Z_t\}_{t \in \Gamma_N}$. Moreover, Floccari and Fu \cite[Theorem~2.2]{FF} showed that the fundamental classes $[Z_t]$, for $t \in \Gamma_N$, span a regular representation of $\Gamma_N$ in the middle cohomology. 

However, when $n$ is odd, the translation action of $\Gamma_N$ on $\{Z_t\}_{t \in 2\Gamma_N}$ factors through $\Gamma_N/\Gamma_N[2]$. To obtain a regular representation of $\Gamma_N$, we therefore need to construct additional algebraic classes. For this purpose, we consider certain divisors on the fixed components $Z_t$. 

We now turn to the case where $N=n+1=2m$ is even. For each $p\in\Gamma_N$, the point $p$ is fixed by $f_{2p}$. Let $E_p\subset Z_{2p}$ be the reduced closure of the locus of subschemes consisting of a length-two subscheme supported at $p$ and $m-1$ distinct free $f_{2p}$-orbits disjoint from $p$. This is an irreducible divisor on $Z_{2p}$, as considered by Floccari \cite[Section~4]{FloccariK3}. Writing $i_t:Z_t\hookrightarrow K_0$ for the inclusion, set
\[
    W_p:=(i_{2p})_*E_p\in\operatorname{CH}^n(K_0).
\]
Let $e_{\Gamma_N[2]}$ be the averaging operator
\[
	e_{\Gamma_N[2]}:=\frac{1}{16}\sum_{a\in \Gamma_N[2]}T_a^*.
\]
Define
\[
	\widetilde{W}_p = (1-e_{\Gamma_N[2]}) W_p,
\]
then
\[
	[\widetilde W_p] \in H^{2n}(K_0,\mathbb Q) \quad \text{and} \quad \sum_{2p=t} \widetilde W_p = 0 \quad (t \in 2\Gamma_N). 
\]

Let $h \in H^2(K_0, \QQ)$ be a $\Gamma_N$-invariant ample rational divisor class. We consider the subspace
\[
    V := \operatorname{Span}_{\mathbb Q} \left( \{h \cup[Z_t] \}_{t \in 2 \Gamma_N} \cup \{[\widetilde W_p]\}_{p \in \Gamma_N} \right) \subset H^{2n}(K_0, \QQ).
\]
All classes in $V$ are algebraic. For each $t\in2\Gamma_N$, the sixteen classes $[\widetilde W_p]$ with $2p=t$ sum to zero. Consequently, we have the upper bound
\[
    \dim_{\QQ} V  \le |2 \Gamma_N| + 15|2 \Gamma_N| = |\Gamma_N|.
\]

\subsubsection{Linear independence and intersection theory}

First, observe that the translation action of $\Gamma_N$
on the two families of algebraic classes satisfies
\[
    T_b^*[Z_t]=[Z_{t-2b}],
    \qquad
    T_b^*[\widetilde W_p]
    =[\widetilde W_{p-b}].
\]
It can be shown that the subspaces generated by $\{h\cup[Z_t]\}_{t\in2\Gamma_N}$ and $\{[\widetilde W_p]\}_{p\in\Gamma_N}$ have zero intersection.

It remains to determine the dimensions of these two subspaces. For this purpose, we construct two families of test schemes $Y_t$, for $t \in 2\Gamma_N$, and $B_q$, for $q \in \Gamma_N$ (see Definition~\ref{glob:def-test-schemes}), such that
\begin{align}\label{intro:intersection}
    \int_{K_0}[Z_{t'}]\cup[Y_t]=(-1)^{m-1}m\,\delta_{t,t'}, \qquad 
    \int_{K_0}[\widetilde W_p]\cup[B_q] = (-1)^mN \left( \delta_{p,q} - \frac1{16}\delta_{2p,2q} \right),
\end{align}
and the only linear relations among the classes $[\widetilde W_p]$ are generated by $\sum_{2p=t}[\widetilde W_p]=0$,  $t\in2\Gamma_N$, i.e.,
\[
    \dim_{\mathbb Q} \operatorname{Span} \{[\widetilde W_p]\}_{p\in\Gamma_N} = |\Gamma_N|-|2\Gamma_N|.
\]
Hence
\[
	\dim_{\mathbb Q}V = |2\Gamma_N| +|\Gamma_N|-|2\Gamma_N| = |\Gamma_N|.
\]

The proof of \eqref{intro:intersection} is the main intersection-theoretic part of this paper. The off-diagonal intersections vanish for geometric reasons, as explained in Section~\ref{glob:sec-test-schemes}. To compute the diagonal intersections, we reduce the problem to intersection theory on Hilbert schemes of points on the plane, following an idea of Nakajima \cite{NakajimaHeisenberg}, and compute the resulting local intersection numbers by equivariant localization. The key step in computing the diagonal intersection of $[W_p]$ with $[B_p]$ is to express the line bundle associated with the local divisor in terms of the determinants of the two eigen-subbundles of the tautological bundle (Lemma~\ref{lem:divisor-determinant}).

\subsubsection{Deformation of the algebraic classes}

By the deformation results of Hassett and Tschinkel \cite{HT}, the relevant automorphisms extend under deformation, and their fixed components $Z_t$ remain algebraic on projective deformations of $K_0$.

Since $Z_t$ is of $\mathrm{K}3^{[m]}$-type and $\Gamma_N[2]$ acts symplectically on it, we have
\[
    (1-e_{\Gamma_N[2]}) H^2(Z_t, \QQ) \subseteq H^2(Z_t, \QQ) \cap H^{1,1}(Z_t, \CC).
\]
This inclusion persists under deformation. Hence, by the Lefschetz $(1,1)$-theorem, the parallel transports of the classes $[\widetilde W_p]$ remain algebraic. Thus, on every projective variety $K$ of $\Kum^n$-type, we construct a subspace consisting of algebraic classes
\[
    V \subset H^{2n}(K, \QQ),
\]
 and it is isomorphic to the regular representation of $\Gamma_N$, see Corollary~\ref{cor:regular-representation} for more details.

\subsubsection{From the Lefschetz standard conjecture to the Hodge conjecture}

By combining the cyclic-module structure in Proposition~\ref{prop:intro_cyclic_module} with Poincar\'e duality and the semisimplicity of polarizable rational Hodge structures we show that for each divisor $d$ of $N$, cup product induces a surjection
\[
    \bigl( S_1^{2(N/d-1)}(K) \cap H^{N/d-1,N/d-1}(K, \CC) \bigr) \otimes_{\QQ} \bigl( V \cap S_d^{2n}(K) \bigr) \longrightarrow S_d^{\mathrm{top}}.
\]
Since every rational Hodge class in the invariant part $S_1^*(K)$ is algebraic and $V$ consists of algebraic classes, we obtain the algebraicity of all classes in $S_d^{\mathrm{top}}$, see Proposition~\ref{hodge:extremal-algebraicity} for more details.

Let $h$ be an ample rational divisor class on $K$. Since $\Gamma_N$ acts trivially on $H^2(K, \QQ)$, the hard Lefschetz isomorphism restricts to an isomorphism
\[
    h^{2N/d-2} \cup - : S_d^{\mathrm{low}} \xrightarrow{\sim} S_d^{\mathrm{top}}.
\]
The Lefschetz standard conjecture implies that its inverse is induced by an algebraic correspondence. In Section~\ref{standard:section}, we study the Lefschetz standard conjecture for varieties of $\Kum^n$-type from Foster's criterion \cite{FosterLSC}, using the results of Donovan--Wang--Zhang \cite[Sections~4--5]{DWZ} which builds on Yang's lifting construction \cite{Yang}. This allows us to deduce the algebraicity of all classes in $S_d^{\mathrm{low}}$.

Finally, choosing algebraic representatives of a basis of $S_d^{\mathrm{low}}$ for each divisor $d$ of $N$, the cyclic-module structure in Proposition~\ref{prop:intro_cyclic_module} gives a morphism from a finite direct sum of Tate twists of $\mathsf h(K)^{\Gamma_N}$ to $\mathsf h(K)$ whose cohomological realization is surjective. By the Lefschetz standard conjecture and Arapura's semisimplicity criterion \cite[Theorem~4.1]{Arapura}, this morphism admits a right inverse. Since $\mathsf h(K)^{\Gamma_N}$ is motivated by the third intermediate Jacobian $J$ of $K$ \cite[Theorem~2.1]{FF}, so is $\mathsf h(K)$. The Hodge conjecture for all powers of $J$ then implies the Hodge conjecture for $K$ and all of its powers.

\subsection*{Acknowledgement}
We would like to thank Qizheng Yin, Salvatore Floccari, and Lie Fu for helpful discussions.

X. Wen is supported by the Chongqing Natural Science Foundation Innovation and Development Joint Fund (CSTB2023NSCQ-LZX0031 and CSTB2024NSCQ-LZX0092) and Chongqing University of Technology Research Start--up Funding Project 2023ZDZ013. Y. Wen is supported by a start--up grant from Zhejiang University.

\subsection*{AI disclosure}

When we were working on another project, we asked ChatGPT (GPT-6 Astra) for references related to this project, and it recommended us \cite{FTV}. While we were reading the paper \cite{FTV} with its help, we found a cyclic module structure similar to that in Proposition~\ref{prop:intro_cyclic_module}. After many discussions, we noticed the importance of such a structure for the study of Hodge conjecture for $\Kum^n$ type varieties. GPT-6 Astra gave us some results, but the result for odd $n$ was still unknown.

After understanding the results for even $n$, we noticed that constructing a regular representation of $\Gamma_N$ consisting of algebraic classes in the middle cohomology would be quite significant. First of all, we considered the standard generalized Kummer variety $K_0$. In further discussions, GPT-6 Astra brought Floccari's construction \cite{FloccariSixfold} to our attention and also suggested several candida test schemes. Since we are familiar with equivariant localization, we applied the idea of Nakajima \cite{NakajimaHeisenberg} to reduce the global intersections to local ones on Hilbert schemes of points on the plane. After some computations, we finally found the choice of test schemes used in this paper.

Since we were not familiar with deformation theory, we asked GPT-6 Astra about how to extend the algebraicity of these classes from the standard case to the deformations. GPT-6 Astra gave us Proposition \ref{prop:deform-algebraic-cycles} along with its proof.

The paper is written by the authors with the help of GPT-6 Astra for fixing typos and improving the readability of the presentation.

\section{Algebraic cycles in middle degree}
\label{sec:algebraic-cycles}

From now on, we assume that $N=n+1=2m$ is even.

\subsection{Divisors over the sixteen fixed points}
\label{glob:divisors}

Recall that, for each $t \in 2\Gamma_N$, the fixed locus of the involution
\[
    f_t:K_0\longrightarrow K_0
\]
has a unique irreducible component $Z_t$ of maximal dimension $2m$. We first give a geometric description of $Z_t$.

Consider the nonempty open subset
\begin{align}\label{def:U_t}
	U_t := \{ (x_1,\ldots,x_m) \in A^m  \mid x_i \neq f_t(x_i),\; \{x_i, f_t(x_i)\} \cap \{x_j, f_t(x_j)\} = \emptyset, \; i \neq j  \}.
\end{align}
The disjoint union of free $f_t$-orbits defines a morphism
\[
    \phi_t: U_t \longrightarrow A^{[N]}, \qquad (x_1, \ldots, x_m) \longmapsto \bigsqcup_{i=1}^m \{x_i, f_t(x_i) \}.
\]
Since $t\in 2\Gamma_N$, we have $mt=0$, and hence
\[
    \Sigma_A\bigl(\phi_t(x_1,\ldots,x_m)\bigr)
    =
    \sum_{i=1}^m(x_i+f_t(x_i))
    =mt=0.
\]
Notice that every subscheme in the image of $\phi_t$ is $f_t$-invariant, then $\phi_t$ factors through $K_0^{f_t}$. Moreover, $U_t$ is irreducible of dimension $2m$ and $\phi_t$ is quasi-finite, the reduced closure of its image is irreducible of dimension $2m$. By the uniqueness of the maximal-dimensional component of $K_0^{f_t}$, we obtain
\begin{equation}\label{glob:Z-free-orbits}
    Z_t = \left(\overline{ \phi_t(U_t)} \right)_{\mathrm{red}}.
\end{equation}

For $b \in \Gamma_N$, the identity
\[
    T_b \circ f_t \circ T_{-b}=f_{t+2b}
\]
implies that
\[
    T_b(Z_t)=Z_{t+2b}.
\]
Thus $\Gamma_N/\Gamma_N[2]$ acts simply transitively
on the index set $2\Gamma_N$.

Let
\[
    \rho:K_0\longrightarrow A^{(N)}_0,
    \qquad
    A^{(N)}_0:=\sigma_N^{-1}(0),
\]
be the restricted Hilbert--Chow morphism, where $\sigma_N:A^{(N)}\to A$ is the summation map. For $\ell\geq1$ and $x\in A$, write
\[
    \Hilb^{\ell}_x(A):= 
    \bigl(\rho_\ell^{-1}(\ell[x])\bigr)_{\mathrm{red}},
    \qquad
    \rho_\ell:A^{[\ell]}\longrightarrow A^{(\ell)}.
\]
By Brian\c{c}on's theorem \cite{Briancon}, the reduced punctual Hilbert scheme $\operatorname{Hilb}^{\ell}_x(A)$ is irreducible of dimension $\ell-1$. It is projective, since $\rho_\ell$ is projective.

For each $t \in 2\Gamma_N$, the involution $f_t$ on $A$ has precisely sixteen fixed points $\{p \in \Gamma_N \mid 2p=t \}$. For each fixed point $p$, we construct a divisor $E_p$ in $Z_t$ as follows. Notice that $\operatorname{Hilb}^2_p(A) \cong \mathbb P(T_pA) \cong \mathbb P^1$. Define $U_{p} \subset A^{m-1}$ similarly as \eqref{def:U_t} by taking $t=2p$.

\begin{definition}\label{glob:def-E}
For each $p \in \Gamma_N$, let $E_p \subset Z_{2p}$ be the Zariski closure of the locus
\[
    \left\{\xi \sqcup \coprod_{i=1}^{m-1} \{x_i,f_{2p}(x_i)\} \; \middle| \; \xi\in\operatorname{Hilb}^2_p(A), \; (x_1, \ldots, x_{m-1}) \in U_{p} \right\}.
\]
\end{definition}

The defining locus is the image of the irreducible variety $\operatorname{Hilb}^2_p(A) \times U_{p}$ under a morphism with finite fibres. Consequently, $E_p$ is irreducible and
\[
    \dim E_p=1+2(m-1)=n.
\]
Since $Z_{2p}$ is smooth of dimension $n+1$, $E_p$ is an irreducible effective Cartier divisor.

Let $i_{2p}: Z_{2p} \hookrightarrow K_0$ denote the inclusion. Define
\[
    W_p:=(i_{2p})_*E_p \in \CH^n(K_0, \QQ).
\]
Then $[W_p]\in H^{2n}(K_0,\mathbb Q)$. Considering the averaging projector
\[
    e_{\Gamma_N[2]}:=\frac{1}{16}\sum_{a\in \Gamma_N[2]}T_a^*,
\]
and define
\[
	\widetilde{W}_p = (1-e_{\Gamma_N[2]}) W_p = W_p - \frac{1}{16}\sum_{2q=2p} W_q
\]
since $T_a^* W_p= W_{p-a}$ and $\{q \in \Gamma_N \mid 2q = 2p \}=p + \Gamma_N[2]$. Notice that

\begin{equation}\label{eq:relations}
	e_{\Gamma_N[2]} Z_t=Z_t, \quad e_{\Gamma_N[2]}\widetilde W_p=0, \quad \text{and} \quad \sum_{p\in\Gamma_N,\; 2p=t}\widetilde{W}_p=0 \quad (t\in2\Gamma_N).
\end{equation}

\begin{remark}
For $p\in A[2]$, the divisors $E_p$ on $Z_0$ correspond to the divisors $R_p$ described by Floccari in~\cite[proof of Lemma~4.4(ii)]{FloccariK3}, and the divisors on the other fixed components are obtained  by translation.

In the six-dimensional case, the divisor $E_p$ coincides with the divisor $S_{2p,p}$ introduced in~\cite[Definition~3.8]{FloccariSixfold}. Moreover, our classes are closely related to the classes $d_{\tau,\alpha}$ constructed by Floccari~\cite[Definitions~5.2 and~6.3]{FloccariSixfold}. Since the class $\delta_{2p}$ in Floccari's notation is $\Gamma_4[2]$-invariant, we have
\[
    (1-e_{\Gamma_4[2]})d_{2p,p} = 4[\widetilde W_p].
\]
Our choice of the projector $1-e_{\Gamma_N[2]}$ is adapted to the construction of the regular representation of $\Gamma_N$.
\end{remark}

We use the same notation for a cycle and its class in the Chow group. Since any ample rational divisor class $h\in\CH^1(K_0, \QQ)$ is $\Gamma_N$-invariant, $ e_{\Gamma_N[2]}(h\cdot Z_t)=h\cdot Z_t$. Together with the second relation in \eqref{eq:relations}, we have
\[
	\operatorname{Span}_{\QQ} \{h\cdot Z_t \mid t \in 2\Gamma_N \} \cap \operatorname{Span}_{\QQ} \{\widetilde{W}_p \mid p \in \Gamma_N \} =0 \; \in \operatorname{CH}^n(K_0, \QQ).
\]
To determine the dimensions of the two cohomological spans, we introduce the following test schemes.

\subsection{Two families of test schemes}
\label{glob:sec-test-schemes}

Fix a point $a\in A\setminus\Gamma_N$. For every $t\in2\Gamma_N$, we have
\[
    a \neq t-a, \qquad m a+ m(t-a)=m t=0.
\]

\begin{definition}\label{glob:def-test-schemes}
For $t\in2\Gamma_N$ and $q\in\Gamma_N$, define
\begin{align}
    Y_t  &:=\left(\rho^{-1}\left(m[a]+m[t-a]\right)\right)_{\mathrm{red}} \cong\Hilb_a^{m}(A) \times \Hilb_{t-a}^{m}(A) \label{glob:Y}  \\
    B_q &:=\left(\rho^{-1}(N[q])\right)_{\mathrm{red}} \cong\Hilb_q^{N}(A). \label{glob:B}
\end{align}
\end{definition}

Consequently, $Y_t$ and $B_q$ are irreducible projective varieties of dimensions
\[
    \dim Y_t=2m-2=n-1, \qquad \dim B_q=N-1=n.
\]
Their fundamental classes therefore satisfy
\[
    [Y_t]\in H^{2n+2}(K_0,\mathbb Q),
    \qquad
    [B_q]\in H^{2n}(K_0,\mathbb Q).
\]
So, their intersections with $[Z_{t'}]$ and $[W_p]$, respectively, have complementary degrees.

First notice that, if $Z_{t'}\cap Y_t \neq \emptyset$, then $f_{t'}$ preserves the set $\{a, t-a\}$. $f_{t'}$ can not preserve $a$, otherwise, $2a=t'$ implies $Na=mt'=0$. So, $f_{t'}$ interchanges the two points, which implies $t=t'$. Then, we obtain
\[
	\int_{K_0}[Z_{t'}] \cup [Y_t]=0 \qquad (t' \neq t).
\] 
Similarly, it is easy to see that $E_p \cap B_q \neq  \emptyset$ if and only if $p=q$. Since $W_p=(i_{2p})_*E_p$, then
\[
	 \int_{K_0}[W_p] \cup [B_q]=0 \qquad (p \neq q).
\]

\section{From global to local: intersection computations}
\label{sec:global-local}

It remains to compute the case when the $t'=t$ and $p=q$. We first identify them with intersection numbers on Hilbert schemes of the plane, and then evaluate these numbers by equivariant localization.

\subsection{Reduction to Hilbert schemes of the plane}
\label{loc:intersection-section}

We first recall Fulton's refined intersection theory \cite[Sections~6.2 and~8.1]{Fulton}. Let $M$ be a smooth complex variety of dimension $d$, and let $C,D \subset M$ be closed subvarieties with $\dim C+\dim D = d$. Consider the Cartesian diagram
\[
    \begin{tikzcd}
        F:=C \times_M D \arrow[r] \arrow[d] & C\times D \arrow[d] \\
        M \arrow[r,hook, "\Delta_M"] & M\times M.
    \end{tikzcd}
\]
Since $\Delta_M$ is a regular embedding of codimension $d$, it induces a refined Gysin homomorphism
\[
    \Delta_M^!: \CH_d(C\times D, \QQ) \longrightarrow \CH_0(F, \QQ).
\]
If $F$ is proper, we define
\[
    \deg_M(C \cdot D) := \deg \bigl(\Delta_M^!([C \times D]) \bigr).
\]

By Poincar\'e duality with supports, the Borel--Moore fundamental classes of $C$ and $D$ determine cohomology classes
\[
    \cl^M(C) \in H_{C^{\mathrm{an}}}^{2 \codim_M C}(M^{\mathrm{an}}, \QQ), \qquad \cl^M(D) \in H_{D^{\mathrm{an}}}^{2\codim_M D} (M^{\mathrm{an}}, \QQ).
\]
We denote by $\mathrm{PD}$ the isomorphism from Borel--Moore homology to cohomology with supports.

The compatibility of cycle class maps with refined Gysin homomorphisms \cite[Section~19.2]{Fulton} gives the commutative diagram
\[
    \begin{tikzcd}
        \CH_d(C \times D, \QQ) \arrow[r, "\Delta_M^!"] \arrow[d, "\cl"'] & \CH_0(F, \QQ) \arrow[d, "\cl"] \\
        H_{2d}^{\mathrm{BM}} ((C \times D)^{\mathrm{an}}, \QQ)\arrow[r, "\Delta_{\mathrm{BM}}^!"]\arrow[d, "\mathrm{PD}"', "\sim"] & H_0^{\mathrm{BM}}(F^{\mathrm{an}}, \QQ) \arrow[d, "\mathrm{PD}", "\sim"'] \\
        H_{(C\times D)^{\mathrm{an}}}^{2d}((M \times M)^{\mathrm{an}}, \QQ) \arrow[r, "\Delta_M^*"] & H_{F^{\mathrm{an}}}^{2d} (M^{\mathrm{an}}, \QQ).
    \end{tikzcd}
\]
Here $\Delta_{\mathrm{BM}}^!$ denotes the corresponding Gysin homomorphism in Borel--Moore homology.

Let $p:F\to\mathrm{pt}$ be the structure morphism. By the compatibility of cycle class maps with proper pushforward \cite[Section~19.1]{Fulton}, we obtain
\begin{align*}
    \deg_M(C\cdot D)
    &= p_* \bigl( \Delta_M^!([C \times D]) \bigr) \\
    &= p_*^{\mathrm{BM}} \bigl( \cl(\Delta_M^!([C \times D])) \bigr)\\
    &= \deg \bigl(\cl^M(C) \cup \cl^M(D) \bigr).
\end{align*}

Let $U\subset M^{\mathrm{an}}$ be an analytic open neighbourhood of the whole intersection $F^{\mathrm{an}}$. By excision, restriction induces an isomorphism
\[
    H_F^{2 \dim M}(M^{\mathrm{an}}, \mathbb Q) \xrightarrow{\ \sim\ } H_F^{2 \dim M}(U, \mathbb Q).
\]
Then, the intersection degree $\deg_M(C\cdot D)$ depends only on an analytic neighbourhood of $F$ in $M$, together with the restrictions of $C$ and $D$ to that neighbourhood.

We now introduce the local models. For $r\geq 1$, let
\[
    \Sigma_r: \bigl(\CC^2\bigr)^{[r]}  \longrightarrow \CC^2, \qquad\cH_r := \Sigma_r^{-1}(0),
\]
where $\Sigma_r$ is the summation map. Translation gives an isomorphism
\begin{equation}\label{loc:translation-splitting}
     \Phi: \CC^2 \times \cH_r  \xrightarrow{\ \sim\ } \bigl(\CC^2 \bigr)^{[r]}, \qquad (b,\zeta) \longmapsto T_b(\zeta).
\end{equation}
Thus, $\mathcal H_r$ is smooth of dimension $2r - 2$. 

Let $\iota: \CC^2 \to \CC^2$ be the involution $z \mapsto -z$.
Consider the open subset
\[
    \cU_m := \left\{(z_1,\ldots,z_m) \in (\CC^2)^m\ \middle|\ z_i\neq 0, \quad z_i \neq \pm z_j \text{ for } i \neq j \right\}.
\]
Define
\[
    \cW_m := \left(\overline{\varphi_m(\cU_m)} \right)_{\mathrm{red}}\subset(\CC^2)^{[N]},
\]
where
\[
    \varphi_m: \cU_m \longrightarrow (\CC^2)^{[N]}, \qquad (z_1, \ldots, z_m) \longmapsto \bigsqcup_{i=1}^m\{z_i, -z_i \}.
\]
The morphism $\varphi_m$ has finite fibres, so $\cW_m$ is irreducible of dimension $2m$. Moreover, $\cW_m$ is a smooth irreducible component of $\bigl((\CC^2)^{[N]} \bigr)^\iota$ and $\cW_m \subset \mathcal H_{2m}$.

Consider the morphism
\[
    \psi_m: \Hilb^2_0(\CC^2) \times \cU_{m-1} \longrightarrow (\CC^2)^{[N]}, \quad (\eta,z_1, \ldots,z_{m-1}) \longmapsto \eta \sqcup \bigsqcup_{i=1}^{m-1}\{z_i,-z_i\}. 
\]
Define
\[
    \cD_m := \left( \overline{\psi_m \bigl(\Hilb^2_0(\CC^2) \times \cU_{m-1}\bigr)} \right)_{\mathrm{red}}.
\]
Since $ \Hilb^2_0(\CC^2)\cong\mathbb P^1$ and $\psi_m$ is quasi-finite, $\cD_m$ is irreducible of dimension $2m-1$. Moreover, every length-two subscheme supported at $0$ is a flat limit of a free $\iota$-orbit, then $\cD_m \subset \cW_m$. Thus, $\cD_m$ is an effective Cartier divisor on $\mathcal W_m$.

The triple $(\cH_{2m},\cW_m,\cD_m)$ provides a local model for $(K_0,Z_{2p},E_p)$ near $B_p$. Similarly, the intersection of $Z_t$ and $Y_t$ can be described locally in terms of $\cH_m$. More precisely, we have the following reduction to intersection theory on Hilbert schemes of the plane.

\begin{proposition}\label{loc:global-reduction}
For $t\in2\Gamma_N$ and $p\in\Gamma_N$, we have
\begin{align}
    \int_{K_0}[Z_t] \cup [Y_t] 
    &= \deg_{\cH_m} \bigl( \Hilb^m_0(\CC^2) \cdot \Hilb^m_0(\CC^2) \bigr), \label{loc:two-support-degree}\\
    \int_{K_0}[W_p]\cup[B_p]
    &= \deg_{\cH_{2m}} \bigl(\cD_m \cdot \Hilb^{2m}_0(\CC^2) \bigr). \label{loc:one-support-degree}
\end{align}
\end{proposition}

\begin{proof}
Recall that
\[
    Y_t = \left(\rho^{-1}(m[a]+m[t-a])\right)_{\mathrm{red}} \cong \Hilb_a^m(A) \times \Hilb_{t-a}^m(A).
\]
We first identify analytic neighbourhoods of the two distinct support points with a neighbourhood of the origin in $\CC^2$. Let $\exp:\CC^2 \to A^{\mathrm{an}}$ be the universal covering homomorphism. Choose a sufficiently small analytic open neighbourhood $\cU$ of the origin such that
\[
    \begin{aligned}
        \theta_1: \cU & \xrightarrow{\sim} \cU_1, & z & \longmapsto a + \exp(z), \\
        \theta_2: \cU & \xrightarrow{\sim} \cU_2, & z & \longmapsto t-a-\exp(z)
    \end{aligned}
\]
are biholomorphisms onto disjoint analytic open subsets of $A^{\mathrm{an}}$. By construction, $f_t \circ \theta_1 = \theta_2$ and $f_t \circ \theta_2 = \theta_1$.

We denote by $\cU^{[r]}$ the analytic open subspace of the corresponding Hilbert scheme parametrizing subschemes supported in $\cU$. We have the following biholomorphism
\[
    \Theta: \cU^{[m]} \times \cU^{[m]} \xrightarrow{\sim} \Omega_t, \quad
    (\xi_1, \xi_2) \longmapsto \theta_1^{[m]}(\xi_1) \sqcup \theta_2^{[m]}(\xi_2),
\]
where $\Omega_t \subset (A^{[N]})^{\mathrm{an}}$ is an analytic open neighbourhood of $Y_t^{\mathrm{an}}$. Then, we have the following Cartesian diagram:
\[
    \begin{tikzcd}
        \bigl(\Hilb_0^m(\CC^2) \times \Hilb_0^m(\CC^2) \bigr)^{\mathrm{an}} \arrow[r, "\sim"] \arrow[d] & Y_t^{\mathrm{an}} \arrow[d] \\
        	\cU^{[m]} \times \cU^{[m]} \arrow[r, "\Theta", "\sim"'] & \Omega_t.
    \end{tikzcd}
\]
Moreover, $f_t\circ\Theta(\xi_1,\xi_2)=\Theta(\xi_2,\xi_1)$.

Since $K_0=\Sigma_A^{-1}(0)$, we have
\[
    \Theta^{-1}(K_0^{\mathrm{an}})=(\Sigma_A\circ\Theta)^{-1}(0).
\]
By \eqref{loc:translation-splitting}, write
\[
    \xi_i = T_{c_i}(\zeta_i), \quad c_i\in\CC^2,\quad \zeta_i \in \cH_m,\quad i=1,2.
\]
Then $\Sigma_m(\xi_i) = mc_i$, and hence
\begin{align*}
    \Sigma_A \circ \Theta(\xi_1, \xi_2)
    &= mt + \exp \bigl( \Sigma_m(\xi_1) - \Sigma_m(\xi_2) \bigr)\\
    &= \exp \bigl( m(c_1 - c_2) \bigr).
\end{align*}
After shrinking $\cU$, the analytic subspace $(\Sigma_A \circ \Theta)^{-1}(0)$ is defined by $c_1=c_2$. Setting $c=c_1=c_2$, we obtain the local model $\CC^2 \times \cH_m \times \cH_m$ for $K_0$.

Under this identification, the involution $f_t$ acts by
\[
    (c, \zeta_1, \zeta_2) \longmapsto (c, \zeta_2, \zeta_1).
\]
Its fixed locus is therefore given by $\zeta_1=\zeta_2$ and has dimension $2m$. By the uniqueness of the maximal-dimensional component of $K_0^{f_t}$, this fixed locus is precisely the local part of $Z_t$. Thus we obtain an isomorphism of analytic germs
\[
    (K_0;Z_t,Y_t)^{\mathrm{an}} \simeq \left( \CC^2 \times \cH_m \times \cH_m; \CC^2 \times \Delta_{\cH_m},  \{0\} \times\Hilb_0^m(\CC^2) \times \Hilb_0^m(\CC^2) \right)^{\mathrm{an}}.
\]

By the analytic locality of intersection degrees, we have
\[
    \int_{K_0}[Z_t] \cup [Y_t] = \deg_{\CC^2 \times \cH_m \times \cH_m}\bigl( (\CC^2 \times \Delta_{\cH_m}) \cdot ( \{0\} \times \Hilb_0^m(\CC^2) \times \Hilb_0^m(\CC^2)) \bigr).
\]
Consider the Cartesian diagram
\[
    \begin{tikzcd}
        \{0\} \times \Hilb_0^m(\CC^2) \arrow[r,hook] \arrow[d] & \{0\} \times \Hilb_0^m(\CC^2) \times \Hilb_0^m(\CC^2) \arrow[d] \\
        \CC^2\times\cH_m \arrow[r,hook, "{\id_{\CC^2} \times \Delta_{\cH_m}}"] & \CC^2 \times \cH_m \times\cH_m.
    \end{tikzcd}
\]
By the compatibility of refined Gysin homomorphisms with exterior products \cite[Section~6.2]{Fulton}, we obtain
\[
    (\id_{\CC^2} \times \Delta_{\cH_m})^!([0] \times [\Hilb_0^m(\CC^2) \times \Hilb_0^m(\CC^2)]) = [0] \times \Delta_{\cH_m}^!([\Hilb_0^m(\CC^2) \times \Hilb_0^m(\CC^2)]).
\]
Taking degrees gives
\[
    \int_{K_0}[Z_t] \cup [Y_t] = \deg \bigl( \Delta_{\cH_m}^! ([\Hilb_0^m(\CC^2) \times \Hilb_0^m(\CC^2)]) \bigr) = \deg_{\cH_m}(\Hilb_0^m(\CC^2) \cdot \Hilb_0^m(\CC^2)),
\]
which proves \eqref{loc:two-support-degree}.

For \eqref{loc:one-support-degree}, recall that $B_p \cong \Hilb_p^N(A)$. Choose a sufficiently small $\iota$-invariant analytic open neighbourhood $\cU$ of the origin such that
\[
    \theta_p: \cU \xrightarrow{\sim} \cU_p, \qquad z \longmapsto p + \exp(z)
\]
is a biholomorphism onto an analytic open neighbourhood of $p$ in $A^{\mathrm{an}}$. The induced map $\theta_p^{[N]}$ identifies $\Hilb_0^N(\CC^2)^{\mathrm{an}}$ with $B_p^{\mathrm{an}}$. Since $Np=0$, we have
\[
    \Sigma_A \circ \theta_p^{[N]}(\xi) = Np + \exp(\Sigma_N(\xi)) = \exp(\Sigma_N(\xi)).
\]
After shrinking $\cU$, the analytic subspace $(\Sigma_A \circ \theta_p^{[N]})^{-1}(0)$ is defined by $\Sigma_N(\xi)=0$.

Moreover, the identity $f_{2p} \circ \theta_p = \theta_p \circ \iota$ identifies free $\iota$-orbits with free $f_{2p}$-orbits. By \eqref{glob:Z-free-orbits} and the definitions of $E_p$, $\cW_m$ and $\cD_m$, taking reduced analytic closures of their defining loci gives an isomorphism of analytic germs
\[
    (K_0; Z_{2p}, E_p, B_p)^{\mathrm{an}}\  \simeq \bigl( \cH_{2m}; \cW_m, \cD_m, \Hilb_0^{2m}(\CC^2) \bigr)^{\mathrm{an}}
\]
along the indicated punctual fibres.

Since $W_p=(i_{2p})_*E_p$ and $i_{2p}$ is a closed immersion, $W_p$ is the fundamental cycle of $E_p$ viewed as a subvariety of $K_0$. By the analytic locality of intersection degrees, we obtain
\[
    \int_{K_0} [W_p] \cup [B_p] = \deg_{\cH_{2m}} \bigl( \cD_m \cdot \Hilb_0^{2m}(\CC^2) \bigr).
\]
This proves \eqref{loc:one-support-degree}.
\end{proof}

\subsection{Equivariant localization}
\label{loc:equivariant-localization}

In this subsection, we compute the two local intersection numbers in Proposition~\ref{loc:global-reduction} via equivariant localization. First, recall the algebraic version of the Atiyah--Bott localization formula in equivariant Chow theory \cite[Theorem~2 and Proposition~6]{EGlocal}. 

Let $\TT$ be an algebraic torus and $M$ be a smooth quasi-projective $\TT$-variety with isolated fixed points, and let $i_p:\{p\}\hookrightarrow M$ denote the inclusion of $p\in M^{\TT}$. For any $\beta\in\CH^*_{\TT}(M,\QQ)$, we have
\[
    \beta = \sum_{p\in M^{\TT}} (i_p)_* \left( \frac{i_p^*\beta}{e_{\TT}(T_pM)} \right) \in \CH^*_{\TT}(M,\QQ) \otimes_{\CH^*_{\TT}(\mathrm{pt},\QQ)} \CH^*_{\TT}(\mathrm{pt},\QQ)_{\mathrm{loc}}.
\]

Although the localization formula holds for nonproper varieties, the pushforward to a point is only defined for proper morphisms. In our applications, the ambient varieties are nonproper, but the intersection classes have proper support. Let $f:F\hookrightarrow M$ be a $\TT$-invariant closed subscheme that is proper over $\CC$. For any $\alpha\in\CH_0^{\TT}(F,\QQ)$, we have
\begin{equation}\label{loc:supported-localization}
    \deg\alpha = \sum_{p\in M^{\TT}}\frac{i_p^*\beta_\alpha}{e_{\TT}(T_pM)},
\end{equation}
where $\beta_\alpha \in \CH_{\TT}^{\dim_{\CC} M}(M, \QQ)$ such that $\beta_\alpha \cap[M]_{\TT} = f_*\alpha$.

Now, let $\TT=(\CC^*)^2$, the action of $\TT$ on $\CC[x,y]$ by
\[
    (t_1,t_2)\cdot x=t_1x, \qquad (t_1,t_2)\cdot y=t_2y,
\]
induces an action on $\bigl(\CC^2\bigr)^{[r]}$. Since summation map is equivariant, the varieties defined in the last subsection are $\TT$-invariant. 

Recall
\begin{align*}
	\bigl((\CC^2)^{[r]}\bigr)^{\TT} 
	&= \{ \text{monomial ideals}\; I \subset \CC[x,y] \mid  \dim_{\CC}\bigl( \CC[x,y]/I \bigr) =r \} \\
	&=\{ \text{partitions} \; \lambda=(\lambda_1\geq\cdots\geq\lambda_\ell>0) \vdash r  \}.
\end{align*}
Indeed, for a partition $\lambda=(\lambda_1\geq\cdots\geq\lambda_\ell>0)$ of $r$, abuse of notation, we identify its Young diagram with
\[
	\lambda = \left\{(i,j)\in\ZZ_{\geq0}^2 \mid 0\leq j<\ell,\quad 0 \leq i < \lambda_{j+1} \right\}.
\]
The corresponding fixed point is the ideal
\[
    I_\lambda
    =
    \bigl(x^iy^j:(i,j)\in\ZZ_{\geq0}^2\setminus\lambda\bigr)
    =
    \bigl(
        x^{\lambda_1}, x^{\lambda_2}y, \ldots, x^{\lambda_\ell}y^{\ell-1}, y^\ell
    \bigr).
\]
Note that every ideal above is supported at 0. Then, $\cH_r^{\TT}=\bigl((\CC^2)^{[r]}\bigr)^{\TT}$.
	
\begin{example}
	Consider the partition $\lambda=(3,2)$ gives
	\[
    	\begin{array}{|c|c|c|}
        	\hline
        	1 & x & x^2 \\ \hline
        	y & xy & \multicolumn{1}{c}{} \\ \cline{1-2}
    	\end{array}
    	\qquad\text{and}\qquad
    	I_{(3,2)}=(x^3,x^2y,y^2).
	\]
\end{example}

Let's first recall $\TT$-equivariant localization theorem. Let $\chi_1,\chi_2\in X^*(\TT)$ be two coordinate characters, given by
\[
    \chi_i(t_1,t_2)=t_i,\qquad i=1,2.
\]
For a character $\chi$ of $\TT$, denote by $\CC_\chi$ the corresponding one-dimensional representation. Set
\[
    u:=c_1^{\TT}(\CC_{\chi_1}),
    \qquad
    v:=c_1^{\TT}(\CC_{\chi_2}).
\]
Then
\[
    \CH^*_{\TT}(\mathrm{pt},\QQ)=\QQ[u,v].
\]

Let $\mathcal V_r$ be the rank-$r$ tautological bundle on $(\CC^2)^{[r]}$. At the fixed point $I_\lambda$, we have
\[
   \cV_r|_{I_\lambda}
    \cong
    \CC[x,y]/I_\lambda
    =
    \bigoplus_{(i,j)\in\lambda}\CC x^iy^j.
\]
Since $\CC x^iy^j$ has weight $iu+jv$, we have
\begin{equation}\label{loc:tautological-weights}
    P_\lambda(u,v) := \left.c_{r-1}^{\TT}(\cV_r)\right|_{I_\lambda} = \prod_{\substack{(i,j) \in \lambda\\(i,j) \neq (0,0)}}(iu+jv).
\end{equation}

For a box $s=(i,j)\in\lambda$, define its arm and leg lengths by
\[
\begin{aligned}
    \arm(s) &:= \#\bigl\{ i'>i:(i',j) \in \lambda \bigr\} = \lambda_{j+1}-i-1,\\
    \leg(s) &:= \#\bigl\{ j'>j:(i,j') \in \lambda \bigr\} = \lambda^{t}_{i+1}-j-1,
\end{aligned}
\]
where $\lambda^{t}$ denotes the transpose partition of $\lambda$.

Recall that the tangent space of $(\CC^2)^{[r]}$ at an ideal $I\subset\CC[x,y]$ is canonically identified with
\[
    T_I(\CC^2)^{[r]} \cong \Hom_{\CC[x,y]}\bigl( I, \CC[x,y]/I \bigr).
\]
Then
\[
    e_{\TT}\bigl(T_{I_\lambda}(\CC^2)^{[r]}\bigr) = \prod_{s\in\lambda}\bigl(\arm(s)u-(\leg(s)+1)v \bigr) \bigl(-(\arm(s)+1)u+\leg(s)v\bigr).
\]
See \cite[Section~2.1]{CE} for more details. The isomorphism \eqref{loc:translation-splitting} is $\TT$-equivariant and induces a decomposition
\[
    T_{I_\lambda}(\CC^2)^{[r]} \cong T_0 \CC^2 \oplus T_{I_\lambda}\cH_r.
\]
Since the action on $\CC[x,y]$ is given by $x\mapsto t_1x$ and $y\mapsto t_2y$, the weights of $T_0\CC^2$ are $-u$ and $-v$. Therefore we obtain
\begin{equation}\label{loc:centered-euler}
    e_{\TT}(T_{I_\lambda}\cH_r) = \frac{1}{uv} \prod_{s \in \lambda}\bigl(\arm(s)u-(\leg(s)+1)v\bigr)\bigl(-(\arm(s)+1)u+\leg(s)v\bigr).
\end{equation}

Let $ \Delta_r$ be the small diagonal of $(\CC^2)^{[r]}$ where $r$ points share the same support. The following lemma follows from the formula of Chaput--Evain \cite{CE}.

\begin{lemma}\label{lem:punctual-class}
With the above notations, we have
	\begin{equation}\label{loc:punctual-class}
    [\Hilb^r_0(\CC^2)]_{\TT} = (-1)^{r-1}r\;c_{r-1}^{\TT}(\mathcal V_r|_{\cH_r})\; \in \; \CH^{r-1}_{\TT}(\cH_r,\QQ).
\end{equation}
\end{lemma}
\begin{proof}
By \cite[Theorem~5.1]{CE},
\begin{equation}\label{loc:small-diagonal-class}
    [\Delta_r]_{\TT} = (-1)^{r-1}r\,c_{r-1}^{\TT}(\mathcal V_r)\; \in\; \CH_{\TT}^{r-1}((\CC^2)^{[r]},\QQ).
\end{equation}
Notice that, under the isomorphism \eqref{loc:translation-splitting}, we have $\Delta_r \cong \CC^2\times\Hilb^r_0(\CC^2)$.

Denote by
\[
    \pi:\CC^2\times\cH_r\longrightarrow\cH_r, \qquad  j_0:\cH_r\hookrightarrow\CC^2\times\cH_r,
    \; Z\longmapsto(0,Z),
\]
the projection and the zero section. Then
\[
	\Phi^*[\Delta_r]_{\TT} = \pi^*[\Hilb^r_0(\CC^2)]_{\TT}.
\]
Using $\pi\circ j_0=\mathrm{id}_{\cH_r}$, we obtain
\[
    [\Hilb^r_0(\CC^2)]_{\TT} = j_0^*\Phi^*[\Delta_r]_{\TT} = (-1)^{r-1}r\, c_{r-1}^{\TT}(\mathcal V_r|_{\cH_r}).
\]
\end{proof}

The following intersection number is a reformulation of the classical result of Ellingsrud--Str{\o}mme \cite[Theorem~1.1]{ESintersection}. We give an alternative proof by  $\TT$-equivariant localization.

\begin{proposition}\label{prop:punctual-self-intersection}
For every $r\geq1$,
\[
    \deg_{\cH_r}\bigl(  \Hilb^r_0(\CC^2)\cdot\Hilb^r_0(\CC^2) \bigr)=(-1)^{r-1}r.
\]
\end{proposition}
\begin{proof}
By \eqref{loc:supported-localization}, Lemma~\ref{lem:punctual-class}, and \eqref{loc:tautological-weights}, we obtain
\begin{equation}\label{loc:self-localization-sum}
    \deg_{\cH_r}(\Hilb^r_0(\CC^2)\cdot \Hilb^r_0(\CC^2)) = \sum_{\lambda\vdash r} \frac{r^2 P_\lambda(u,v)^2} {e_{\TT}(T_{I_\lambda}\cH_r)}.
\end{equation}

We claim the RHS of \eqref{loc:self-localization-sum} is regular at $v=0$. Indeed, for a partition $\lambda\vdash r$ with $\ell$ rows, by \eqref{loc:tautological-weights}, the factors of $P_\lambda(u,v)$ divisible by $v$ correspond precisely to the $\ell-1$ boxes $(0,j)\in\lambda$ with $j>0$, i.e.,
\[
    \ord_{v=0}P_\lambda(u,v)
    =\ell-1.
\]

On the other hand, in \eqref{loc:centered-euler}, the factor $-(\arm(s)+1)u+\leg(s)v$ is nonzero at $v=0$ for every $s\in\lambda$, so the zeros come from the case when $\arm(s)=0$. Since each row contains exactly one box with $\arm(s)=0$, thus we have
\[
    \ord_{v=0} e_{\TT}(T_{I_\lambda}\cH_r) = \ell-1.
\]

Consequently,
\[
    \ord_{v=0}\left(\frac{P_\lambda(u,v)^2} {e_{\TT}(T_{I_\lambda}\cH_r)}\right) = \ell-1.
\]
So every summand in \eqref{loc:self-localization-sum} is regular at $v=0$. Notice that the LHS of \eqref{loc:self-localization-sum} is a rational number independent of $u,v$. Taking $v=0$ won't affect the computation, and all summands vanish except the following case.

For $\lambda=(r)$, we have
\begin{align}
	P_{(r)}(u,v) &= (r-1)!u^{r-1}, \\
	e_{\TT}(T_{I_{(r)}}\cH_r)\big|_{v=0} &=\prod_{a=1}^{r-1}(au)(-(a+1)u)\\
    &=(-1)^{r-1}(r-1)!r!u^{2r-2}.
\end{align}
Thus, we arrive at the conclusion
\begin{align}
    \deg_{\cH_r}(\Hilb^r_0(\CC^2)\cdot \Hilb^r_0(\CC^2))
    &= \frac{r^2((r-1)!)^2u^{2r-2}}{(-1)^{r-1}(r-1)!r!u^{2r-2}} \\
    &=(-1)^{r-1}r.
\end{align}
\end{proof}

We now compute the second local intersection number \eqref{loc:one-support-degree}. Since $\cW_m$ is contained in the fixed locus of the involution
\[
    \iota: (x,y) \longmapsto (-x,-y),
\]
the restriction of the tautological bundle $\mathcal V_N$ to $\cW_m$ admits a decomposition into eigen-subbundles
\[
   \cV_N|_{\cW_m} = \cV^+ \oplus \cV^-.
\]

\begin{lemma}\label{lem:divisor-determinant}
Let $L=\cO_{\cW_m}(\cD_m)$, equipped with the canonical $\TT$-linearization associated with the invariant Cartier divisor $\cD_m$. Then there is an isomorphism of $\TT$-equivariant line bundles
\[
    L \simeq \left( \det \cV^+ \otimes (\det \cV^-)^{-1} \right)^{\otimes2}.
\]
\end{lemma}
\begin{proof}
The natural $\cO_{\cW_m}$-algebra structure on $\cV_N|_{\cW_m}$ gives a trace pairing
\[
    q(a,b) = \operatorname{Tr}_{\cV_N|_{\cW_m}/\cO_{\cW_m}}(ab)
\]
which is $\TT$-invariant. Since $\iota$ preserves the trace, $\cV^+$ and $\cV^-$ are orthogonal. So $q$ induces symmetric bilinear forms
\[
    q_\pm: \cV^\pm\otimes\cV^\pm \longrightarrow \cO_{\cW_m},
\]
which induces a morphism
\[
    q_\pm^\sharp: \cV^\pm \longrightarrow (\cV^\pm)^\vee.
\]
Then, we have $\TT$-invariant sections
\[
    \delta_\pm := \det(q_\pm^\sharp) \in H^0\bigl( \cW_m,(\det\cV^\pm )^{-2} \bigr).
\]
Their quotient $\sigma := \delta_-/\delta_+$ is a nonzero $\TT$-invariant rational section of $\left( \det\cV^+ \otimes (\det\cV^-)^{-1} \right)^{\otimes2}$.

We claim 
\[
    \ddiv(\sigma)=\cD_m.
\]

Indeed, suppose
 \[
	I \in \cW_m \quad \text{such that} \quad 0 \notin \Supp(\mathbb C[x,y]/I) = \{p_1, \ldots, p_k \}.
\]
Choose $z=ax+by$ such that $z(p_i) \neq 0$ for $i=1, \ldots, k$. Then $z$ is invertible in $\CC[x,y]/I$. Hence, $z$ is an invertible section of the tautological bundle over an open neighbourhood $I \in U \subset \cW_m$. Since
\[
	\iota(za) = \iota(z)\iota(a) = -za \quad \text{for} \quad a \in \cV^+
\]
i.e., $za \in \cV^-$, multiplication by $z$ induces an isomorphism
\[
    m_z:\cV^+|_U\xrightarrow{\sim}\cV^-|_U.
\]

After shrinking $U$, let $e_1, \ldots, e_m$ be a local frame of $\cV^+|_U$, then $ze_1,\ldots, ze_m$ form a local frame of $\cV^-|_U$, and we have
\[
q_{-}(ze_i, ze_j) =  \operatorname{Tr} (z^2e_ie_j) = q_+(e_i, z^2e_j).
\]
In the induced local trivialization, the rational section $\sigma|_U$ is represented by
\[
    \det\left(m_{z^2}|_{\cV^+|_U}\right).
\]
Since $z$ is invertible, this determinant is a unit on $U$. Hence $\sigma$ has neither zeros nor poles on $U$. Thus, we have
\[ 
	\Supp(\ddiv \sigma) \subseteq \{I \in \cW_m \mid 0 \in \Supp(\CC[x,y]/I) \}.
\]

Next we show that $\cD_m$ is the only prime divisor contained in this locus. By \cite[Theorem~2.3]{CGGS}, the natural map
\[
    \pi: \cW_m \longrightarrow \Sym^m (\CC^2 / \langle \iota \rangle)
\]
is a projective symplectic resolution. Moreover, by \cite[Lemma~2.11]{KaledinPoisson}, $\pi$ is semismall.

Let $o \in \CC^2/\langle \iota \rangle$ be the image of the origin, and consider
\[
    S := \left\{ [o] + \xi: \xi \in \Sym^{m-1}(\CC^2 / \langle \iota \rangle) \right\} \subset \Sym^m(\CC^2 / \langle \iota \rangle).
\]
The addition morphism
\[
    \Sym^{m-1}(\CC^2 / \langle \iota \rangle) \longrightarrow S, \qquad \xi \longmapsto [o] + \xi,
\]
is an isomorphism onto $S$ with its reduced induced structure. In particular, $S$ is irreducible of codimension two. By definition, we have set-theoretic equality
\[
	\pi^{-1}(S) = \{I \in \cW_m \mid 0 \in \Supp(\CC[x,y]/I )\}.
\]

Suppose that $E$ is a prime divisor in $\pi^{-1}(S)$, and let $c$ be the codimension of $\pi(E)$ in $\Sym^m(\CC^2 / \langle \iota \rangle)$, then, $c\geq2$. Since $\pi$ is birational and $E$ is a divisor, the generic fibre of $E \to \pi(E)$ has dimension $c-1$. Since $\pi$ is semismall, then we have
\[
    2(c-1)\leq c.
\]
So $c=2$, and therefore $\pi(E)=S$. 

Notice that, by the definition of $\cD_m$, we have
\[
	\cD_m = \left(\overline{\pi^{-1}(S^\circ)}\right)_{\mathrm{red}}, 
\]
where
\[
	S^\circ := \left\{ [o] + \sum_{i=1}^{m-1}[y_i] \in S \;\middle|\; y_i \neq o,\quad y_i \neq y_j \; (i \neq j) \right\}
\]
is the open dense subset in $S$. Since $\pi(E)=S$, the intersection $E \cap \pi^{-1}(S^\circ)$ is dense in $E$. Then, $E \subseteq \cD_m$.  As both $E$ and $\cD_m$ are prime divisors, we obtain $E=\cD_m$. Hence, $\ddiv \sigma = a \cD_m$.

It remains to show that $a=1$. By the definition of $\cD_m$, a general point of $\cD_m$ corresponds to a subscheme of the form
\[
    \eta \sqcup \bigsqcup_{i=1}^{m-1}\{p_i,-p_i\}, \qquad \eta \in \Hilb^2_0(\CC^2).
\]
After a linear change of coordinates $x,y$ on $\CC^2$, we may assume that $\eta$ is defined by the ideal $(x^2,y)$. Consider the flat family of length-two subschemes $\eta_t$ defined by
\[
    I_t=(x^2-t,y).
\]
We obtain a morphism
\[
    \gamma: B \longrightarrow \cW_m, \qquad t \longmapsto \eta_t \sqcup \bigsqcup_{i=1}^{m-1} \{ p_i, -p_i \},
\]
where $B \subset \CC$ is a Zariski open neighbourhood
of $0$ such that
\[
    \Supp(\eta_t) \cap \bigcup_{i=1}^{m-1}\{ p_i, -p_i \} = \emptyset \quad \text{for all}\; t \in B.
\]
By construction of $\gamma$, $\gamma(0) \in \cD_m$, $\gamma(t) \notin \cD_m$ for $t \neq 0$, and by base change for the universal family, we have an isomorphism of $\cO_B$-algebras
\[
    \gamma^*(\cV_N|_{\cW_m})
    \cong
    \frac{\cO_B[x]}{(x^2-t)}
    \times
    \prod_{i=1}^{m-1}(\cO_B \oplus \cO_B).
\]
For the first factor, the invariant and anti-invariant
parts are generated by $1$ and $x$, respectively,
and the restricted trace pairings satisfy
\[
    q_+(1,1)=\operatorname{Tr}(1)=2,
    \qquad
    q_-(x,x)=\operatorname{Tr}(x^2)=2t.
\]
On each of the remaining factors $\cO_B\oplus\cO_B$, the involution $\iota$ exchanges the two summands. Hence its invariant and anti-invariant parts are generated by $(1,1)$ and $(1,-1)$, respectively.
\[
    q_+\bigl((1,1),(1,1)\bigr)=2,
    \qquad
    q_-\bigl((1,-1),(1,-1)\bigr)=2.
\]
Then, the matrices of $\gamma^*q_+$ and $\gamma^*q_-$ with respect to the above frames are
\[
    \begin{pmatrix}
        2 & 0 & \cdots & 0 \\
        0 & 2 & \cdots & 0 \\
        \vdots & \vdots & \ddots & \vdots \\
        0 & 0 & \cdots & 2
    \end{pmatrix},
    \qquad
    \begin{pmatrix}
        2t & 0 & \cdots & 0 \\
        0 & 2 & \cdots & 0 \\
        \vdots & \vdots & \ddots & \vdots \\
        0 & 0 & \cdots & 2
    \end{pmatrix},
\]
respectively. Taking determinants, $\gamma^*\delta_+$ and $\gamma^*\delta_-$ are represented by $2^m$ and $2^mt$. Thus, in the induced trivialization, $\gamma^*\sigma$ is represented by 
\[
    \frac{2^mt}{2^m}=t. 
\]
Consequently,
\[
    a \operatorname{mult}_0(\gamma^*\cD_m) = \ord_0(\gamma^*\sigma) =1.
\]
Hence, the rational section $\sigma$ thus induces a $\TT$-equivariant isomorphism
\[
    \cO_{\cW_m}(\cD_m) \xrightarrow{\sim} \left(\det\cV^+\otimes(\det\cV^-)^{-1} \right)^{\otimes2}.
\]
\end{proof}

\begin{proposition}\label{loc:divisor-intersection}
For every $m\geq1$, we have
\[
    \deg_{\cH_{2m}}\bigl(
        \cD_m \cdot \Hilb^{2m}_0(\CC^2)
    \bigr)=(-1)^m\,2m.
\]
\end{proposition}

\begin{proof}
Recall that $\cW_m$ is a smooth $\TT$-invariant subvariety of $\cH_N$ of dimension $N$, and $\cD_m$ is an effective Cartier divisor on $\cW_m$. Consider the inclusions
\[
    \cD_m \xhookrightarrow{i} \cW_m \xhookrightarrow{j} \cH_N,
\]
where $j$ is a regular embedding of codimension $N-2$, and $i$ is a Cartier divisor embedding. 

Let 
\[
	F:=\cW_m \times_{\cH_N} \Hilb^{N}_0(\CC^2), \quad E:=\cD_m \times_{\cH_N} \Hilb^{N}_0(\CC^2).
\]
We have Cartesian diagram
\[
\begin{tikzcd}
	E \arrow[r,"\iota"] \arrow[d] & F \arrow[r] \arrow[d,"f"] & \Hilb^{N}_0(\CC^2) \arrow[d,"h"]\\
	\cD_m \arrow[r,"i"] & \cW_m \arrow[r,"j"] & \cH_N.
\end{tikzcd}
\]
To distinguish equivariant Chow homology from cohomology, write
\[
    [\Hilb^N_0(\CC^2)]_{\TT}^{\mathrm{fund}} \in \CH_{N-1}^{\TT}(\Hilb^N_0(\CC^2),\QQ) \quad \text{and} \quad [\Hilb^N_0(\CC^2)]_{\TT} \in \CH_{\TT}^{N-1}(\cH_N,\QQ)
\]
for the equivariant fundamental class, and the corresponding equivariant Chow cohomology class on $\cH_N$.

The refined Gysin pullback gives
\[
    j^![\Hilb^N_0(\CC^2)]_{\TT}^{\mathrm{fund}} \in \CH^{\TT}_1(F,\QQ).
\]

Let $L$ be the line bundle defined in Lemma~\ref{lem:divisor-determinant}. By functoriality of refined Gysin maps and the Cartier divisor formula \cite[Sections~6.2 and~6.5]{Fulton},
\begin{align}
	\iota_*(j\circ i)^![\Hilb^N_0(\CC^2)]_{\TT}^{\mathrm{fund}} 
	&= \iota_*i^!j^![\Hilb^N_0(\CC^2)]_{\TT}^{\mathrm{fund}} \\
	&=c_1^{\TT}(L|_F) \cap j^![\Hilb^N_0(\CC^2)]_{\TT}^{\mathrm{fund}}.
\end{align}
Taking degrees, we have
\begin{equation}\label{loc:divisor-refined-degree}
\deg_{\cH_N}\bigl(\cD_m\cdot\Hilb^N_0(\CC^2)\bigr) = \deg_F \left(c_1^{\TT}(L|_F) \cap j^![\Hilb^N_0(\CC^2)]_{\TT}^{\mathrm{fund}} \right).
\end{equation}
Notice that
\begin{align}
f_*j^![\Hilb^N_0(\CC^2)]_{\TT}^{\mathrm{fund}} 
&= j^!\left(h_*[\Hilb^N_0(\CC^2)]_{\TT}^{\mathrm{fund}}\right)\\
&= j^*[\Hilb^N_0(\CC^2)]_{\TT} \cap [\cW_m]_{\TT},
\end{align}
Then projection formula therefore gives
\begin{align}
f_*\left(c_1^{\TT}(L|_F) \cap j^![\Hilb^N_0(\CC^2)]_{\TT}^{\mathrm{fund}}\right)
&= c_1^{\TT}(L) \cap f_*j^![\Hilb^N_0(\CC^2)]_{\TT}^{\mathrm{fund}}\\
&= \left( c_1^{\TT}(L) \cdot j^*[\Hilb^N_0(\CC^2)]_{\TT} \right)\cap[\cW_m]_{\TT} 
\end{align}
in $\CH_0^{\TT}(\cW_m,\QQ)$.

Now, applying equivariant localization \eqref{loc:supported-localization} to the above formula on $\cW_m$, together with Lemma~\ref{lem:punctual-class}, and \eqref{loc:tautological-weights}, we have
\begin{align}\label{loc:divisor-localization-sum}
	\eqref{loc:divisor-refined-degree} = \sum_{\lambda\in\Lambda_m}
    \frac{-N \, c_1^{\TT}(L)|_{I_\lambda} \; P_\lambda(u,v)}{e_{\TT}(T_{I_\lambda}\cW_m)},
\end{align}
where $ \Lambda_m = \{\lambda\vdash N:I_\lambda\in\cW_m\}$ indexes $\TT$-fixed points in $\cW_m$. Since
\[
    T_{I_\lambda}\cW_m = \bigl( T_{I_\lambda}(\CC^2)^{[N]} \bigr)^\iota, \quad \iota:(x,y)\mapsto(-x,-y).
\]
Thus, we have
\begin{align}\label{loc:fixed-component-euler}
e_{\TT}(T_{I_\lambda} \cW_m) = \prod_{\substack{s\in\lambda \\ \arm(s) + \leg(s) \text{ odd}}} \bigl(\arm(s) u-( \leg(s) + 1) v \bigr) \cdot \bigl(-(\arm(s) + 1) u + \leg(s) v \bigr).
\end{align}

Similarly as before, we estimate the zero orders of numerator and denominator of \eqref{loc:divisor-localization-sum} at $v = 0$. Let $\lambda$ have $\ell$ rows, and suppose its distinct row lengths occur with multiplicities $k_1,\ldots,k_q$. By \eqref{loc:tautological-weights},
\[
    \ord_{v=0}P_\lambda(u,v)=\ell-1.
\]
On the other hand, a factor in \eqref{loc:fixed-component-euler} vanishes at $v=0$ precisely when $\arm(s)=0$ and $\leg(s)$ is odd. Among the terminal boxes of $k_j$ equal rows, exactly $\lfloor k_j/2\rfloor$ satisfy this condition. Therefore
\begin{equation}\label{loc:fixed-euler-vanishing}
    \ord_{v=0} e_{\TT}(T_{I_\lambda}\cW_m) = \sum_{j=1}^q \left\lfloor \frac{k_j}{2} \right\rfloor \leq \left \lfloor \frac{\ell}{2} \right \rfloor.
\end{equation}
Thus every summand is regular at $v=0$. 

When $\ell \geq 3$, the corresponding summand in \eqref{loc:divisor-localization-sum} vanishes at $v = 0$. When $\ell = 2$ and if the row lengths are distinct, the denominator is nonzero at $v = 0$, but $P_\lambda(u,0) = 0$, so the corresponding summand vanishes. Hence only
\[
    \lambda = (N) \qquad\text{and} \qquad \lambda=(m,m)
\]
may survive.

For $\lambda=(m,m)$, by Lemma~\ref{lem:divisor-determinant}, we have
\begin{align}
    c_1^{\TT}(L)|_{I_{(m,m)}}
    &= 2\left( c_1^{\TT}(\det\mathcal V^+) - c_1^{\TT}(\det\mathcal V^-) \right)\Big|_{I_{(m,m)}}\\
    &= 2 \sum_{i=0}^{m-1} \left( (-1)^i iu + (-1)^{i+1}(iu+v) \right)\\
    &= -2v \sum_{i=0}^{m-1}(-1)^i.
\end{align}
I.e., $c_1^{\TT}(L)|_{I_{(m,m)}}(u,0)=0$.

For $\lambda=(N)$, we have
\begin{align}\label{loc:row-divisor-weight}
    c_1^{\TT}(L)|_{I_{(N)}}
    &=2\left( \sum_{i=0}^{m-1}2iu  - \sum_{i=0}^{m-1}(2i+1)u \right)\\
    &=-Nu.
\end{align}
Moreover, by \eqref{loc:tautological-weights} and \eqref{loc:fixed-component-euler},
\[
    P_{(N)}(u,v)=(N-1)!u^{N-1}, \quad e_{\TT}(T_{I_{(N)}}\cW_m) \big|_{v=0} = \prod_{j=1}^{m} (-2ju)((2j-1)u) = (-1)^mN!u^N.
\]

All in all, the only surviving term in \eqref{loc:divisor-localization-sum} is
\begin{align}
    \deg_{\cH_N}\bigl(
        \cD_m\cdot\Hilb^N_0(\CC^2)
    \bigr)
    &=
    \frac{-N(-Nu)(N-1)!u^{N-1}}
         {(-1)^mN!u^N}\\
    &=(-1)^mN.
\end{align}
\end{proof}

Combining Proposition~\ref{loc:global-reduction} with Propositions~\ref{prop:punctual-self-intersection} and~\ref{loc:divisor-intersection}, together with the vanishing of off-diagonal intersections established in Section~\ref{glob:sec-test-schemes}, we obtain the intersection formulas~\eqref{intro:intersection}:
\[
	\int_{K_0}[Z_{t'}]\cup[Y_t]=(-1)^{m-1}m\,\delta_{t,t'}, \qquad 
    \int_{K_0}[W_p]\cup[B_q] =(-1)^mN\,\delta_{p,q}.
\]

In particular, the classes $[Z_t]$, for $t \in 2\Gamma_N$, are linearly independent. Moreover, by the definition of $\widetilde W_p$, we have
\[
    \int_{K_0} [\widetilde W_p] \cup [B_q] = (-1)^mN \left( \delta_{p,q} - \frac{1}{16}\delta_{2p,2q} \right).
\]
Thus, the only linear relations among the classes $[\widetilde W_p]$ are generated by
\[
    \sum_{2p=t} [\widetilde W_p] = 0, \qquad t \in 2\Gamma_N.
\]

\section{Deformation and the Hodge conjecture}
\label{sec:deformation-hodge}

We now pass from the standard model $K_0=K^n(A)$ to its projective deformations.

\subsection{Deformation of the cycles}\label{def:section}

Let $K$ be a projective variety of $\Kum^n$-type, and fix parallel transport from $K_0$ to $K$ along a chain of smooth proper deformations. We use this transport to identify the groups $\Gamma_N$ on the two varieties. By abuse of notation, we still denote the parallel transports of $Z_t$ and $W_p$ by $Z_t$ and $W_p$, respectively.

\begin{proposition}\label{prop:deform-algebraic-cycles}
The parallel transports 
\[
    [Z_t]\in H^{2n-2}(K,\QQ),\quad t\in2\Gamma_N,
    \quad\text{and}\quad
    [\widetilde W_p]\in H^{2n}(K,\QQ),\quad p\in\Gamma_N,
\]
are algebraic.
\end{proposition}

\begin{proof}
By \cite[Theorem~2.1 and Proposition~3.1]{HT}, the action of $\Gamma_N\rtimes\langle f_0\rangle$ extends under deformation. After a finite \'etale base change, this gives a fibrewise action on the deformation family. The relative fixed loci are smooth and proper over the base. Then, each maximal fixed component $Z_t$ deforms to a smooth submanifold of $K$. Since $K$ is projective, $Z_t$ is algebraic.

For $t=2p$, the involution $f_t$ is conjugate to $f_0$ by $T_p$. Hence $Z_t$ is of $\mathrm{K}3^{[m]}$-type by \cite[Theorem~3.9]{KMO, KMOerr}. 

For $a\in\Gamma_N[2]$, we have $T_af_tT_{-a}=f_{t+2a}=f_t$. Thus $T_a$ preserves the fixed locus of $f_t$, and hence its unique maximal-dimensional component $Z_t$. Since $f_t$ is symplectic, $Z_t$ is symplectic. The restriction of the symplectic form of $K$ generates $H^{2,0}(Z_t,\CC)$ and is fixed by $\Gamma_N[2]$, so we have
\[
    (1-e_{\Gamma_N[2]})H^2(Z_t,\QQ)
    \subset H^2(Z_t,\QQ)\cap H^{1,1}(Z_t,\CC),
\]
which holds on every fibre of the deformation.

On the original fibre, recall
\[
    [\widetilde W_p] =(i_{2p})_*\bigl((1-e_{\Gamma_N[2]})[E_p]\bigr).
\]
By the above argument we know that the parallel transport of $(1-e_{\Gamma_N[2]})[E_p]$ remains a rational $(1,1)$-class. By the Lefschetz $(1,1)$-theorem, it is algebraic on the projective fibre $Z_{2p}\subset K$. Therefore, $[\widetilde W_p]$ is algebraic.
\end{proof}

As a corollary, we have

\begin{corollary}\label{cor:regular-representation}
Let $h$ be an ample rational divisor class on $K$. Then
\[
    V:=\operatorname{Span}_{\QQ}
    \left(
        \{h\cup[Z_t]\}_{t\in2\Gamma_N}
        \cup
        \{[\widetilde W_p]\}_{p\in\Gamma_N}
    \right)
    \subset H^{2n}(K,\QQ)
\]
consists of algebraic classes and is isomorphic to the regular representation of $\Gamma_N$.
\end{corollary}

\subsection{The Lefschetz standard conjecture}
\label{standard:section}

For varieties of generalized Kummer type, Foster \cite{FosterDegrees} proved the Lefschetz standard conjecture in a range of cohomological degrees. In particular, the conjecture holds in all degrees when $n+1$ is prime. Later, Foster \cite{FosterLSC} established the conjecture for $\Kum^n$-type varieties with $n$ even and gave a general criterion in terms of Fourier--Mukai equivalences. 

Recently, building on Yang's lifting construction \cite{Yang}, Donovan--Wang--Zhang \cite{DWZ} constructed Fourier--Mukai equivalences between projective generalized Kummer varieties in every dimension, with locally free kernels that are slope-stable with respect to suitable ample classes.

Recently, building on Yang's lifting construction \cite{Yang}, in their proof of the D-equivalence conjecture for varieties of generalized Kummer type, Donovan--Wang--Zhang \cite{DWZ} constructed Fourier--Mukai equivalences between projective generalized Kummer varieties in every dimension, with locally free kernels that are slope-stable with respect to suitable ample classes.

Together with Foster's criterion, their construction establishes the Lefschetz standard conjecture in arbitrary dimension.

\begin{proposition}\label{prop:standard:lefschetz}
Let $K$ be a projective variety of $\Kum^n$-type, with $n\geq2$. Then the Lefschetz standard conjecture holds for $K$. In particular, for any ample rational divisor class $h$ and every $0\leq k\leq2n$, the inverse of the hard Lefschetz isomorphism
\[
    h^{2n-k}\cup-:
    H^k(K,\QQ)\xrightarrow{\sim}H^{4n-k}(K,\QQ)
\]
is induced by an algebraic correspondence in
$\CH^k(K\times K,\QQ)$.
\end{proposition}
\begin{proof}
By \cite[Proposition~4.2]{DWZ} and the discussion following Equation~(4) in \cite{DWZ}, there exist projective generalized Kummer varieties $X$ and $Y$ of dimension $2n$ and a Fourier--Mukai equivalence between them whose kernel $E$ is a locally free sheaf of positive rank. By \cite[Lemmas~5.3--5.4]{DWZ}, $E$ is slope-stable with respect to an ample class on $X \times Y$.

Since $b_2(X)=7$, the parity assumption in \cite[Theorem~9.2]{FosterLSC} is satisfied. That theorem therefore implies the Lefschetz standard conjecture for every projective variety deformation equivalent to $X$, and hence for $K$.
\end{proof}

\subsection{Proof of the Hodge conjecture}
\label{hodge:section}

Let $J$ be the third intermediate Jacobian of $K$. Recall, the invariant homological motive $\mathsf h(K)^{\Gamma_N}$ is motivated by $J$ \cite[Theorem~2.1]{FF}, and that the Hodge conjecture holds for every power of $J$ \cite[Theorem~1.3]{FloccariK3}. In particular, every rational Hodge class in $S_1^*(K)$ is algebraic.

By Corollary~\ref{cor:regular-representation}, we have constructed a regular representation $V\subset H^{2n}(K,\QQ)$ of $\Gamma_N$ consisting of algebraic classes. On the other hand, for each $d\mid N$, the spaces $S_d^{\mathrm{low}}$ and $S_d^{\mathrm{top}}$ are Tate Hodge structures, and every character of order $d$ occurs in each with multiplicity one \cite[Corollaries~6.4--6.5]{FF}.

If we can show
\begin{equation}\label{surj}
	\{\text{certain invariant algebraic classes}\} \; \cup \; \bigl( V\cap S_d^{2n}(K) \bigr) \xtwoheadrightarrow{\hspace{0.1cm}} S_d^{\mathrm{top}}, 
\end{equation}
then $S_d^{\mathrm{top}}$ consists of algebraic classes. The Lefschetz standard conjecture (see Proposition~\ref{prop:standard:lefschetz}) implies that the inverse of
\[
    h^{2N/d-2} \cup - : S_d^{\mathrm{low}}  \xrightarrow{\;\; \sim \;\;}S_d^{\mathrm{top}}
\]
is induced by an algebraic correspondence. Hence $S_d^{\mathrm{low}}$ also consists of algebraic classes. Finally, the cyclic-module structure (see Proposition~\ref{prop:intro_cyclic_module}) gives a surjection
\[
    S_1^*(K)\otimes S_d^{\mathrm{low}}
    \longrightarrow S_d^*(K)
\]
of rational Hodge structures. Hence, the Hodge conjecture holds for $K$.

It remains to show \eqref{surj}.

\begin{proposition}\label{hodge:extremal-algebraicity}
For every divisor $d$ of $N$, all classes in $S_d^{\mathrm{low}}$ and $S_d^{\mathrm{top}}$ are algebraic.
\end{proposition}

\begin{proof}
Let $V$ be the vector space defined in Corollary~\ref{cor:regular-representation}. We first show that cup product induces a surjection
\[
    S_1^{2(N/d-1)}(K) \otimes_{\QQ} \bigl( V \cap S_d^{2n}(K) \bigr) \longrightarrow S_d^{\mathrm{top}}.
\]

Fix a character $\chi$ of order $d$ and choose
\[
    0 \neq w_\chi \in (V \otimes_{\QQ} \CC)_\chi.
\]
By Poincar\'e duality and the $\Gamma_N$-invariance of the intersection pairing, there exists
\[
    v_{\chi^{-1}} \in H^{2n}(K, \CC)_{\chi^{-1}}
\]
such that
\begin{equation}\label{hodge:nonzero-pairing}
    \int_K w_\chi \cup v_{\chi^{-1}} \neq 0.
\end{equation}

By the cyclic-module structure (see Proposition~\ref{prop:intro_cyclic_module}), we have
\[
    v_{\chi^{-1}} = \beta_\chi \cup \eta_{\chi^{-1}}, \quad \text{for} \quad \beta_\chi \in S_1^{2(N/d-1)}(K) \otimes_{\QQ} \CC \quad \text{and} \quad 0 \neq \eta_{\chi^{-1}} \in (S_d^{\mathrm{low}} \otimes_{\QQ} \CC)_{\chi^{-1}}.
\]
Substituting into \eqref{hodge:nonzero-pairing}, we obtain
\[
    \int_K (\beta_\chi \cup w_\chi) \cup \eta_{\chi^{-1}} \neq 0.
\]
Thus,
\[
    0 \neq \beta_\chi \cup w_\chi \in (S_d^{\mathrm{top}} \otimes_{\QQ} \CC)_\chi.
\]
Since $(S_d^{\mathrm{top}} \otimes_{\QQ} \CC)_\chi$ is one-dimensional for every character $\chi$ of order $d$, the above cup-product map is surjective after extension of scalars to $\CC$, and hence over $\QQ$.

Notice that this cup-product map is a morphism of polarizable rational Hodge structures. Since both $V \cap S_d^{2n}(K)$ and $S_d^{\mathrm{top}}$ are Tate Hodge structures, the semisimplicity of polarizable rational Hodge structures implies that cup product restricts to a surjection
\begin{equation}\label{hodge:middle-to-top}
    \bigl( S_1^{2(N/d-1)}(K) \cap H^{N/d-1,N/d-1}(K, \CC) \bigr) \otimes_{\QQ} \bigl( V \cap S_d^{2n}(K) \bigr) \xtwoheadrightarrow{\hspace{0.1cm}} S_d^{\mathrm{top}}.
\end{equation}
Since every rational Hodge class in $S_1^*(K)$ is algebraic and $V$ consists of algebraic classes, all classes in $S_d^{\mathrm{top}}$ are algebraic.

Let $h$ be an ample rational divisor class on $K$. Since $\Gamma_N$ acts trivially on $H^2(K, \QQ)$, the hard Lefschetz isomorphism restricts to an isomorphism
\[
    h^{2N/d-2} \cup - : S_d^{\mathrm{low}} \xrightarrow{\sim} S_d^{\mathrm{top}}.
\]
By Proposition~\ref{prop:standard:lefschetz}, its inverse is induced by an algebraic correspondence. Hence all classes in $S_d^{\mathrm{low}}$ are algebraic.
\end{proof}

We now complete the proof of the Hodge conjecture,
including the assertion for all powers.

\begin{proof}[Proof of Theorem~\ref{intro:hodge}]
As mentioned above, the above proposition implies that the Hodge conjecture holds for $K$.

To extend this conclusion to all powers, we work with homological motives. Choose algebraic cycles in $\CH^{N-N/d}(K,\QQ)$ whose classes form a basis of $S_d^{\mathrm{low}}$. Then we have 
\begin{equation}\label{hodge:motivic-generation}
    \bigoplus_{d\mid N}
    \left( \mathsf{h}(K)^{\Gamma_N} \left(-N+\frac Nd\right)\right)^{\oplus\dim_{\QQ}S_d^{\mathrm{low}}}\longrightarrow \mathsf{h}(K).
\end{equation}


By Proposition~\ref{prop:standard:lefschetz}, the Lefschetz standard conjecture holds for $K$. Arapura's semisimplicity criterion \cite[Theorem~4.1]{Arapura} implies that the tensor subcategory of rational homological motives generated by $\mathsf h(K)$ is semisimple abelian. Since the cohomological realization of \eqref{hodge:motivic-generation} is surjective, this morphism admits a right inverse. Then, $\mathsf h(K)$ is a direct summand of a finite direct sum of Tate twists of $\mathsf h(K)^{\Gamma_N}$.

Since $\mathsf h(K)^{\Gamma_N}$ is motivated by $J$ \cite[Theorem~2.1]{FF}, so is $\mathsf h(K)$. In particular, for every $r\geq1$, the motive $\mathsf h(K^r)$ is a direct summand of a finite direct sum of Tate twists of motives of powers of $J$. The Hodge conjecture for all powers of $J$ \cite[Theorem~1.3]{FloccariK3} implies the Hodge conjecture for all powers of $K$.
\end{proof}

\end{document}